\documentclass[11pt,a4paper]{amsart}

\usepackage[textwidth=139mm,textheight=228mm,centering]{geometry}
\usepackage[T1]{fontenc}
\usepackage{lmodern}
\usepackage{amssymb}
\usepackage[hidelinks]{hyperref}
\hypersetup{
  pdftitle={A harmonic diffeomorphism from the disk onto a complete
    parabolic plane},
  pdfauthor={Anestis Fotiadis},
  pdflang={en}
}

\newcommand{\R}{\mathbb R}
\newcommand{\C}{\mathbb C}
\newcommand{\D}{\mathbb D}
\newtheorem*{theorem}{Theorem}
\newtheorem*{lemma}{Lemma}
\begin{document}

\title[A harmonic diffeomorphism onto a parabolic plane]{%
  A harmonic diffeomorphism from the disk\\
  onto a complete parabolic plane}
\author{Anestis Fotiadis}
\address{Department of Mathematics, Aristotle University of Thessaloniki,
  Thessaloniki 54124, Greece}
\email{fotiadisanestis@math.auth.gr}
\date{December 2026}
\subjclass[2020]{Primary 58E20, 53C43; Secondary 30F20}
\keywords{Harmonic diffeomorphism, parabolic surface, warped product}

\begin{abstract}
We construct an explicit harmonic diffeomorphism from the unit disk onto a complete
real-analytic surface conformally equivalent to the complex plane. This
answers a question of G\'alvez and disproves a conjecture of Mazet,
Rodr\'iguez and Rosenberg.
\end{abstract}

\maketitle

\section{Introduction}

A map between Riemannian surfaces is \emph{harmonic} if its tension field
vanishes, that is, if it is a critical point of the energy for compactly
supported variations. Does the unit disk $\D$ admit a harmonic
diffeomorphism onto a complete surface conformally equivalent to the
complex plane $\C$? Heinz~\cite{He} proved that no such map exists for the
Euclidean metric on $\C$, and used this to give a proof of Bernstein's
theorem, since the vertical projection of an entire minimal graph is a
harmonic diffeomorphism from the graph, with its conformal structure, onto
the base; see the introductions of~\cite{CR} and~\cite{MRR}.

In dimension two, harmonicity is invariant under conformal changes of the
source metric, so the disk may equivalently be endowed with its Euclidean
metric or its complete Poincar\'e metric. A conformal change of the target
metric, however, generally alters the harmonic map equation. It is
therefore natural to ask how much of Heinz's theorem depends on the
flatness of the target. Schoen~\cite{Sc} extended Heinz's
theorem to complete targets of nonnegative Gaussian curvature; this result
is recalled and improved in~\cite[Proposition~3]{MRR}, and it is
attributed to Schoen and Yau in~\cite[\S7.3]{FM}.

A noncompact Riemann surface is \emph{parabolic} if every subharmonic
function on it that is bounded above is constant. By uniformization, a
simply connected noncompact surface is parabolic precisely when it has the
conformal type of $\C$. The question above was posed by J.~A.~G\'alvez, as
recorded by Fern\'andez and Mira~\cite[\S7.3]{FM}. Mazet, Rodr\'iguez and
Rosenberg~\cite[Introduction]{MRR} conjectured that there is no harmonic
diffeomorphism from $\D$ onto $\R^2$ with a complete parabolic metric.
Without completeness such maps can be obtained from the harmonic
diffeomorphisms of Alarc\'on and Souam onto twice-punctured
spheres~\cite[Theorem~I(i)]{AS} by passing to universal coverings.

In the opposite direction, Collin and Rosenberg~\cite[Theorem~4]{CR} constructed
harmonic diffeomorphisms from $\C$ onto the hyperbolic plane by
projecting entire minimal graphs of parabolic conformal type. G\'alvez
and Rosenberg~\cite[Theorem~5.1]{GR} extended this construction to
Hadamard surfaces with curvature bounded above by a negative constant.

The following theorem answers G\'alvez's question affirmatively and
disproves the conjecture of Mazet, Rodr\'iguez and Rosenberg.

\begin{theorem}
Consider the real-analytic metric on $\R^2$, with Cartesian coordinates
$(r,t)$, given by
\[
 h=dr^2+f(r)^2\,dt^2,\qquad
 f(r)=\cosh r+\sinh r\sin r.
\]
Then $(\R^2,h)$ is complete and conformally equivalent to $\C$, and there
exists a harmonic diffeomorphism from $\D$ onto $(\R^2,h)$.
\end{theorem}

The diffeomorphism $F$ constructed in Section~\ref{sec:proof} has the
explicit inverse
\[
 F^{-1}(r,t)=\tan\Big(\frac{\pi}{4a}\big(u(r)+it\big)\Big),
 \qquad
 u(r)=\int_0^r\frac{ds}{\sqrt{1+f(s)^2}},
\]
where $a=\lim_{r\to\infty}u(r)$ is finite. Here $(r,t)\mapsto u(r)+it$ maps
the surface onto the strip $\lvert\operatorname{Re}z\rvert<a$, and
$z\mapsto\tan\big(\pi z/(4a)\big)$ maps this strip conformally onto $\D$.
We state the inverse because it requires only one integration, whereas $F$
itself involves the inverse function of $u$.

The curvature of $h$ is $K=-f''/f$, where
$f''(r)=(1+2\cos r)\cosh r$. Thus $K(0)=-3$ and $K(\pi)=1$, while
$K(r)=-(e^{2r}+1)/2$ for $r=3\pi/2+2n\pi$ with $n\ge0$, so $K$ takes both
signs and is unbounded below. We do not know whether a complete parabolic
plane with curvature bounded below, in particular with bounded curvature,
can be the target of a harmonic diffeomorphism from $\D$.

Schoen and Yau asked whether surfaces related by a harmonic
diffeomorphism are quasiconformally related; see~\cite[Introduction]{CR}
and~\cite[p.~255]{AS}. Markovic~\cite[Theorem~1.1]{Ma} answered this negatively with
surfaces of infinite topological type, and Collin and Rosenberg with a
harmonic diffeomorphism from $\C$ onto the hyperbolic plane. The present
example is a further negative answer, with the roles of the disk and the
plane exchanged. Indeed, composing a quasiconformal homeomorphism of $\D$
onto $(\R^2,h)$ with a conformal map of $(\R^2,h)$ onto $\C$ would give a
quasiconformal homeomorphism of $\D$ onto $\C$, and no such homeomorphism
exists; see~\cite[p.~848]{Ma}. Thus $\D$ and $(\R^2,h)$ are
not quasiconformally
equivalent, and in particular the map in the theorem is not
quasiconformal.

The construction is explicit and the proof is elementary. We look for a
harmonic diffeomorphism
of the product form $(x,y)\mapsto(\rho(x),y)$ from a vertical strip onto
$(\R^2,h)$. For such maps the harmonic map equations reduce to
$\rho''=f(\rho)f'(\rho)$, which has the first integral
$(\rho')^2-f(\rho)^2=c$, with $c$ constant. This reduction is well known.
Maps of this form are a special case of the traveling-wave ansatz
of~\cite[\S2.4]{FP}. If we set $z=e^{x+iy}$ in the source and take $t$
modulo $2\pi$ in the target, they descend to rotationally symmetric
harmonic maps between annuli. For such maps Kalaj~\cite{Ka2} obtained, in
our notation, the integral
$x=\int dr/\sqrt{f(r)^2+c}$, which for $c=1$ is the function $u$ above.

We choose $c=1$ and take $\rho$ to be the inverse of $u$, so the strip has
width $2a$, which is finite when $(1+f^2)^{-1/2}$ is integrable. The
target, on the other hand, is conformally the plane when $1/f$ is not
integrable at either end, because a primitive of $1/f$ is an isothermal
coordinate on it. The key observation is that one can choose $f$ so that
both conditions hold.

\section*{Methodology}
Motivated by our work on inverse coordinates for harmonic maps, we asked
whether the zero mean curvature equation for graphs could be used to settle
an open problem. Building on this idea, ChatGPT (OpenAI, Astra~6.3)
proposed a metric together with a family of harmonic maps onto it, arising
as vertical projections of maximal graphs in a Lorentzian product, and
outlined a proof based on them. To simplify matters, we singled out one
explicit map from this family, and we later simplified the example further
with the help of ChatGPT, arriving at the present choice of $f$ and at the
short proof of the Lemma in Section~\ref{sec:proof}. The proof given here
checks harmonicity by a direct
computation instead of using maximal graphs. We used Claude (Anthropic,
Opus~5.5) to check computations symbolically and numerically, to check
references, and to help write up the results clearly and concisely.
Claude also suggested the explicit formula for $F^{-1}$.
In addition, we used ChatGPT and Claude to obtain pre-submission
assessments of the mathematical arguments and references.
The proof does not rely on numerical data or computer calculations; the
checks mentioned above served only as verification. We take full
responsibility for the content of this paper.

\section{Proof of the theorem}\label{sec:proof}

Let $f(r)=\cosh r+\sinh r\sin r$ and $M=(\R^2,h)$, where
$h=dr^2+f(r)^2\,dt^2$ and $(r,t)$ are Cartesian coordinates. Apart from
the smoothness of $f$, the proof uses only the following properties.

\begin{lemma}
The function $f$ is positive and even, and
\begin{equation}\label{eq:integrals}
  \int_0^\infty\frac{dr}{f(r)}=\infty,
  \qquad
  \int_0^\infty\frac{dr}{\sqrt{1+f(r)^2}}<\infty.
\end{equation}
\end{lemma}

We prove the Lemma at the end of the section and first deduce the theorem
from it. The first condition in~\eqref{eq:integrals} determines the
conformal type of $M$, and the second ensures that the strip mapped onto
$M$ has finite width.

\subsection*{The target surface}
Since $f$ is positive and real-analytic, $h$ is a real-analytic metric. It
is complete. Indeed, let $\gamma=(r,t)\colon[0,b)\to M$, $0<b\le\infty$, be
a piecewise $C^1$ curve of finite length $L$. Since
$|\gamma'|_h^2=r'^2+f(r)^2t'^2$, we have $|r'|\le|\gamma'|_h$, so $r$ stays
in $[r(0)-L,r(0)+L]$. If $m>0$ is the minimum of $f$ on this interval, then
$m\,|t'|\le f(r)\,|t'|\le|\gamma'|_h$, so $|t-t(0)|\le L/m$.
Thus $\gamma$ stays in a compact rectangle. Hence every divergent curve,
that is, every curve that eventually leaves each compact set, has infinite
length, which is equivalent to completeness by the Hopf--Rinow theorem.

The coordinate $S(r)=\int_0^r ds/f(s)$ satisfies $dS=dr/f(r)$, so
$h=f(r)^2(dS^2+dt^2)$ with $r=r(S)$. Since $f$ is even, $S$ is odd, so
$S(r)\to\pm\infty$ as $r\to\pm\infty$ by the first condition
in~\eqref{eq:integrals}. As $S'=1/f>0$, the function $S$ is a diffeomorphism
of $\R$ onto $\R$, and $(r,t)\mapsto S(r)+it$ is a diffeomorphism of $M$
onto $\C$, which is conformal because it pulls back the Euclidean metric
to $f(r)^{-2}h$. This proves the first assertion of the theorem.

\subsection*{Harmonic maps of product form}
Let $N$ be a Riemannian surface with Christoffel symbols $\Gamma^k_{ij}$ in
local coordinates. In these coordinates, a $C^2$ map
$\varphi=(\varphi^1,\varphi^2)$ from a domain of $\C$, with its flat
metric, into $N$ is harmonic if and only if its tension field vanishes,
that is,
\[
 \Delta\varphi^k+\sum_{i,j=1}^{2}\Gamma^k_{ij}(\varphi)\,
 \langle\nabla\varphi^i,\nabla\varphi^j\rangle=0,\qquad k=1,2,
\]
where $\Delta$, $\nabla$ and $\langle\cdot,\cdot\rangle$ are the Euclidean
Laplacian, gradient and inner product. In the coordinates $(r,t)$, the
nonzero Christoffel symbols of $h$ are $\Gamma^r_{tt}=-ff'$ and
$\Gamma^t_{rt}=\Gamma^t_{tr}=f'/f$. Hence a $C^2$ map $(r,t)$ from a
domain of $\C$ into $M$ is harmonic if and only if
\begin{equation}\label{eq:harmonic}
 \Delta r-f(r)f'(r)\,|\nabla t|^2=0,\qquad
 \Delta t+\frac{2f'(r)}{f(r)}\,\langle\nabla r,\nabla t\rangle=0.
\end{equation}

Let
\[
 u(r)=\int_0^r\frac{ds}{\sqrt{1+f(s)^2}},
 \qquad
 a=\int_0^\infty\frac{ds}{\sqrt{1+f(s)^2}},
\]
where $a$ is finite by the second condition in~\eqref{eq:integrals}. Like
$S$, the function $u$ is odd, and $u'>0$, so $u$ is a diffeomorphism of
$\R$ onto $(-a,a)$. Let $\rho\colon(-a,a)\to\R$ be its inverse. Since
$\rho'=1/u'(\rho)$, we have
\begin{equation}\label{eq:rho}
 \rho'=\sqrt{1+f(\rho)^2},\qquad \rho''=f(\rho)f'(\rho),
\end{equation}
where the second identity follows by differentiating the first.

Let $\Sigma=\{x+iy\in\C:\ |x|<a\}$ and $H(x,y)=\big(\rho(x),y\big)$.
Then $H$ is a diffeomorphism of $\Sigma$ onto $\R^2$. For $r=\rho(x)$ and
$t=y$ we have $\nabla r=(\rho',0)$ and $\nabla t=(0,1)$, so $\Delta t=0$
and $\langle\nabla r,\nabla t\rangle=0$, while
$\Delta r=\rho''=f(r)f'(r)\,|\nabla t|^2$ by~\eqref{eq:rho}. Thus
\eqref{eq:harmonic} holds, and $H$ is a harmonic diffeomorphism of the
strip $\Sigma$ onto $M$.

\subsection*{From the strip to the disk}
For $w\in\D$ let
\[
 \Phi(w)=\frac{4a}{\pi}\arctan w=\frac{2a}{\pi i}\log\frac{1+iw}{1-iw}.
\]
The map $w\mapsto(1+iw)/(1-iw)$ sends $\D$ onto the right half-plane, which
the principal branch of the logarithm maps conformally onto
$\{\zeta:|\operatorname{Im}\zeta|<\pi/2\}$. Hence $\Phi$ maps $\D$
conformally onto $\Sigma$. The composition of a harmonic map with a
conformal map of its source is harmonic, so $F=H\circ\Phi$ is a harmonic
diffeomorphism of $\D$ onto $M$. Explicitly, since $H^{-1}(r,t)=u(r)+it$
and $\Phi^{-1}(z)=\tan\big(\pi z/(4a)\big)$,
\[
 F(w)=\big(\rho(\operatorname{Re}\Phi(w)),\operatorname{Im}\Phi(w)\big),
 \qquad
 F^{-1}(r,t)=\tan\Big(\frac{\pi}{4a}\big(u(r)+it\big)\Big).
\]
This proves the theorem, and it remains to prove the Lemma.

\begin{proof}[Proof of the Lemma]
As $\sinh$ and $\sin$ are odd, $f$ is even. Since $|\sin r|\le1$, we have
$f(r)\ge\cosh r-|\sinh r|=e^{-|r|}>0$.
Put $p(r)=(1+\sin r)/2$, so that $0\le p\le1$ and
\[
 f(r)=e^r\,p(r)+e^{-r}\big(1-p(r)\big).
\]
For $A,B>0$ we have
\begin{equation}\label{eq:period}
 \int_0^{2\pi}\frac{dr}{A\,p(r)+B\big(1-p(r)\big)}=\frac{2\pi}{\sqrt{AB}}.
\end{equation}
Indeed, the integrand has period $2\pi$ and $p(r+\pi/2)=\cos^2(r/2)$, so
the integral equals
\[
 \int_{-\pi}^{\pi}\frac{dr}{A\cos^2(r/2)+B\sin^2(r/2)}
 =2\int_{-\infty}^{\infty}\frac{dv}{A+Bv^2}
 =\frac{2\pi}{\sqrt{AB}},
\]
where $v=\tan(r/2)$.

For $n\ge0$ let $I_n=[2n\pi,\,2(n+1)\pi]$. On $I_n$ we have
$f\le e^{2(n+1)\pi}p+e^{-2n\pi}(1-p)$, so by~\eqref{eq:period}
\[
 \int_{I_n}\frac{dr}{f(r)}
 \ge\frac{2\pi}{\sqrt{e^{2(n+1)\pi}e^{-2n\pi}}}
 =2\pi e^{-\pi},
\]
and summing over $n\ge0$ gives $\int_0^\infty dr/f=\infty$.

On $I_n$ we also have $f\ge e^{2n\pi}p$, and
$1+e^{2n\pi}p=(1+e^{2n\pi})\,p+(1-p)$. Since
$\sqrt{1+x^2}\ge(1+x)/\sqrt2$ for $x\ge0$, it follows
from~\eqref{eq:period} that
\[
 \int_{I_n}\frac{dr}{\sqrt{1+f(r)^2}}
 \le\sqrt2\int_{I_n}\frac{dr}{1+e^{2n\pi}p(r)}
 =\frac{2\sqrt2\,\pi}{\sqrt{1+e^{2n\pi}}}
 \le2\sqrt2\,\pi\,e^{-n\pi}.
\]
Hence $\int_0^\infty dr/\sqrt{1+f^2}\le2\sqrt2\,\pi\sum_{n\ge0}e^{-n\pi}
<\infty$.
\end{proof}

\end{document}